\documentclass[review]{elsarticle}

\usepackage[mathlines]{lineno}
\usepackage{lineno,hyperref}
\usepackage{amsmath}
\usepackage{cases}
\journal{arXiv}
\usepackage{amscd}
\usepackage{mathrsfs}
\usepackage{multirow}
\usepackage{amsfonts}
\usepackage{graphicx}
\usepackage{amsmath,amscd,stmaryrd,amssymb,array, amsfonts,amsmath,amssymb}
\usepackage{amsthm}
\usepackage{enumitem}
\usepackage{epstopdf}
\usepackage{caption}
\usepackage{subfigure}
\usepackage{float}
\usepackage{xcolor}
\usepackage[justification=centering]{caption}
\usepackage[top=4cm, bottom=4cm, left=2.6cm, right=2.6cm, footskip=2cm]{geometry}

\numberwithin{figure}{section}
 \numberwithin{equation}{section}

\newtheorem{theorem}{Theorem}[section]
\newtheorem{proposition}[theorem]{Proposition}
\newtheorem{definition}[theorem]{Definition}

\newtheorem{lemma}[theorem]{Lemma}
\newtheorem{remark}[theorem]{Remark}

\allowdisplaybreaks[4]

\newcommand{\R}{\mathbb{R}}

\newcommand{\cC}{{\mathcal C}}

\newcommand{\cS}{{\mathcal S}}

\def\mb{\mbox}

\def\be{\begin{equation}}
\def\ee{\end{equation}}
\def\bes{\begin{equation*}}
\def\ees{\end{equation*}}

\def\ba{\begin{array}}
\def\ea{\end{array}}
\def\benu{\begin{enumerate}}
\def\eenu{\end{enumerate}}
\def\bt{\begin{theorem}}
\def\et{\end{theorem}}
\def\bp{\begin{proposition}}
\def\ep{\end{proposition}}
\def\bl{\begin{lemma}}
\def\el{\end{lemma}}
\def\br{\begin{remark}}
\def\er{\end{remark}}
\def\bd{\begin{definition}}
\def\ed{\end{definition}}

\def\a{\alpha}
\def\b{\beta}

\def\de{\delta}

\def\lam{\lambda}

\def\ve{\varepsilon}

\def\gam{\gamma}

\def\vt{\vartheta}

\def\A{\forall}
\def\ol{\overline}

\def\Cup{\bigcup}
\def\w{\omega}
\def\0{\theta}

\def\.{\cdot}
\def\~{\tilde}

\def\ra{\rightarrow}

\def \de{\delta}

\def\8{\infty}
\def\X{\times}
\def\({\left(}
\def\){\right)}
\def\[{\left[}
\def\]{\right]}
\def\<{\langle}
\def\>{\rangle}
\def\|{\Vert}

\def\mcC{\mathcal{C}}

\def\Hs{\hspace{1cm}}\def\hs{\hspace{0.5cm}}
\def\Vs{\vskip8pt}\def\vs{\vskip4pt}

\def\({\left(}
\def\){\right)}
\def\kp{\kappa}

\begin{document}

\begin{frontmatter}
\title{Generalized  Retarded Gronwall-Bellman and Halanay-type\\
     Inequalities  and the Stability Analysis of
         Mackey-Glass\\ and Mass-spring-damper Models}

\author[mymainaddress]{Mengran Li}
\ead{lmrmath@tju.edu.cn}

\author[mymainaddress]{Desheng  Li\corref{mycorrespondingauthor}}
\cortext[mycorrespondingauthor]{Corresponding author}
\ead{lidsmath@tju.edu.cn}

\address[mymainaddress]{School of Mathematics,  Tianjin University, Tianjin 300072,  China}

\begin{abstract}In this paper we first establish uniform exponential decay estimates  for a generalized  retarded Gronwall-Bellman inequality under an optimal hypothesis on the integral kernel and thus  partially solves an open question proposed in the literature.  Then we revisit the  Halanay-type inequality $\dot{y}(t)\leq -a(t)y(t)+b(t)\|y_{t}\|_{\mathcal C}+u(t)$ with possibly sign-changing coefficient $a(t)$ and unbounded input $u(t)$. By a delicate application of the generalized Gronwall-Bellman inequality we prove some new results under less restrictive assumptions.
Our results provide a unified effective tool for robust  stability analysis of nonlinear delay systems. 
As applications, we derive new stability criteria for a general  Mackey-Glass equation  and a mass-spring-damper model with time-varying  delays and external inputs under weaker hypotheses.
\end{abstract}
\vs
\begin{keyword}Retarded Gronwall-Bellman inequality; Halanay-type inequality; Mackey-Glass model; mass-spring-damper model; stability analysis.
\vs
\noindent{\em 2020MSC}\,:\,\,\,\,\,34K20, 34K25, 34K38, 93D09, 93D20, 93D23, 93D25.
\end{keyword}
\end{frontmatter}

\section{Introduction}
Time delays arise naturally and are often inevitable in a wide range of practical systems, including biological, signal transmission, and mechanical systems \cite{Fri,PSZ}. Their presence may induce complex dynamical behaviors such as oscillations, instability, and even chaos. This makes the stability analysis of time-delay systems considerably  challenging and calls for more effective analytical tools. 

Lyapunov-Krasovskii and Lyapunov-Razumikhin methods have been widely used for the stability analysis of systems involving time delays \cite{Fri,HHAW,Krasovskii,NEPPF,Razumikhin,ZBin2}. 
These methods can successfully establish stability properties of systems without  explicitly solving the system equations. However, they often face challenges in constructing suitable Lyapunov-like functions and involve substantial computational complexity. Moreover, for systems with time-varying delays, many existing results require additional assumptions on the delay functions $r(t)$, such as  $\dot{r}(t)\leq \theta<1$ (see, e.g., \cite{CPX,ZCHZ}).

Another effective approach to deal with nonlinear delay systems is to employ appropriate delay differential or integral inequalities. Research along this line can be traced back to the earlier work of Halanay  \cite{Halanay}, in which  the author proposed a fundamental inequality which is now known as the Halanay inequality: 
\bes
\dot{y}(t)\leq -a y(t)+b\|y_t\|_{\cC},\Hs t\geq t_0,
\ees
where $a>b>0$ are constants,   $\cC=C([-r,0])$, and $y_t\in \cC$ denotes the history segment defined by
\bes
y_t(s)=y(t+s),\Hs s\in[-r,0].
\ees
It asserts that a solution of the inequality  admits an exponential decay with decay rate $\lam$ determined by the characteristic equation $-\lam=-a+be^{\lam r}.$
The Halanay inequality turned out to be very efficient in the investigation of stability properties  and control design of dynamical systems with delay \cite{Fri,KF,Sel}. Therefore there have appeared many extensions in the literature;
see, e.g., \cite{AB,CSL,DHS,Fri,GP,GH,MGO,NNT,TT}.

In most practical systems, the system coefficients are not necessarily constant but may depend on time \cite{BBI,LY}. For such nonautonomous systems, it is often impossible to characterize stability criteria directly through the distribution of characteristic roots. 
Furthermore, Halanay-type inequalities with constant coefficients may no longer be applicable. Consequently, developing Halanay-type inequalities with time-varying coefficients is of particular interest  and has attracted much attention.

Considerable progress has been made to  Halanay-type inequalities of the following form
\be\label{e:1.1}
\dot{y}(t)\leq -a(t)y(t)+b(t)\|y_{t}\|_{\mcC}+u(t),\Hs t\geq 0
\ee
 in the past two decades \cite{CH,DHKS,DHS,Wen,ZXL}, where $a,b\in C(\R_+)$, 
and $u$ is a nonnegative function representing  external input. In many previous studies, $u$ is assumed to be bounded or locally essentially bounded. 
In addition, it is often required that $a(t)$ has a positive lower bound along with the assumption that $a(t)-b(t)$ has a positive lower bound or $b(t)/a(t)\leq q<1$ for all $t$.
Although these requirements  were relaxed to some extent in \cite{LZHD,LLC1,ZCCZ} etc., the existing results appear to be a little  restrictive when applying to certain concrete systems in practice.



A better way to deal with differential inequalities like \eqref{e:1.1} is to put them into appropriate  integral inequalities. This naturally leads to Gronwall-Bellman-type inequalities.
In this present work we start from  the following  retarded  inequality:
\be\label{e:1.2}
y(t)\leq E(t,\tau)\|y_{\tau}\|_{\mcC}+\int_\tau^t K(t,s)\|y_s\|_{\mcC}\,ds+\sup_{s\in[\tau,t]}\rho(s),\Hs \forall t\geq\tau\geq0.
\ee
Here $E(t,s)$ and $K(t,s)$ are nonnegative measurable functions on $\R_+^2$ satisfying
\be\label{e:Kc}
\vt:=\sup_{t\geq s\geq 0}E(t,s)<\8,\hs \kp:=\sup_{t\geq 0}\int_0^t K(t,s)ds<\8,
\ee
and $E$ further satisfies
\be\label{e:Ec}
\lim_{t\ra+\infty}E(t+s,s)=0 \hs \mbox{uniformly w.r.t.}\,\,s\in\R_+.
\ee
The function  $\rho\in C(\R_+)$ ($\rho\geq 0$) corresponds to external inputs. This type of inequality involving time delay has been extensively studied  in \cite{LLJ}. In the case where $\rho(t)\equiv \rho\geq 0$ is a constant, it was shown that if $\kp<1/({1+\vt})$ then there exist $M,\lam,\gam>0$ such that
\bes
\|y_t\|_\cC\leq M\|\phi\|_\cC e^{-\lam t}+\gam\rho,\Hs t\geq 0
\ees
for all nonnegative functions $y$ satisfying the inequality, where $\phi$ is the initial value of $y$. This result seems to be quite effective  in the study of asymptotic  properties of delay differential systems; see \cite[Sect. 3]{LLJ} and \cite{LWWY}.
Here we develop a new iteration technique and improve the result by relaxing the requirement $\kp<1/(1+\vt)$ to the optimal case $\kp<1$; furthermore, we allow $\rho(t)$ to be an unbounded function on $\R_+$; see Theorem \ref{th:e}. Our result gives a positive answer to an open question proposed in \cite[Remark 1.6]{LLJ}.
\vs
Then we revisit the Halanay-type inequality \eqref{e:1.1}. Via a careful mathematical analysis and delicate application of the decay estimate established for \eqref{e:1.2}, we obtain a unified  uniform exponential decay estimate under less restrictive  assumptions that permit  the coefficient function $a(t)$ to change sign on $\R_+$ and the input $u$ to be unbounded. It is worth mentioning that our result in this line yields different conclusions against different cases of the input $u$.
For instance, in the case $u$ is a bounded function it gives uniform exponential decay estimate, whereas in the case $\int_t^{t+T} u(s)ds\ra 0$ as $t\ra\8$ ($T>0$ is fixed) it yields uniform asymptotic stability result of the null solution. See Theorem \ref{th:ii} and remarks therein.

Applications of theoretical results are always of particular interest. Here we consider  the stability of the Mackey-Glass (MG) model and the mass-spring-damper (MSD) model, both involving time-varying  delays and external inputs.
The  MG model was first introduced by Mackey and Glass \cite{MG} to describe hematopoiesis characterized by a single-humped production rate. It has since been used to model physiological processes such as the oscillatory behavior of blood cells in chronic myeloid leukemia. In clinical settings, external supplementation or therapeutic stimulation can be incorporated into the model through an input term \cite{JCP,RCH,SDL}. The asymptotic behavior and stability properties of such models have received extensive attention, particularly when the coefficient functions are nonnegative and no external input is present; see, e.g., \cite{BB,BB2,BBI,TYX,WLZ} and the references therein. In this paper, we consider a more general MG model involving two bounded time-varying delays and an external input, and establish stability results under assumptions that allow the coefficient $a(t)$ to change sign.

The MSD model is a classical dynamical model with broad engineering applications. Existing studies have mainly focused on systems with constant coefficients \cite{ACMK,ZCCZ}. Although some works have allowed the damping or stiffness coefficients to vary with time, the effects of time delays remain less understood \cite{FMH,LY}. For models involving external forces, these terms are typically given explicitly \cite{LLT,TIW,ZCCZ}, while external inputs are often assumed to be essentially bounded \cite{WHWS}. These considerations lead us to study an MSD model with time-varying damping and stiffness coefficients, a general history-dependent force, and a locally integrable external input, and to derive corresponding stability estimates.

The remainder of this paper is organized as follows. In Section \ref{s2} we introduce some notations and concepts used throughout the paper. In Sections \ref{s:2} and \ref{s3} we establish some uniform estimates for the solutions of the Gronwall-Bellman-type integral inequality \eqref{e:1.2} and the Halanay-type inequality \eqref{e:1.1}, respectively.  Section \ref{s:4.2} consists of a simple stability analysis for a general Mackey-Glass model, and Section \ref{s:4.3} is devoted to the mass-spring-damper model.

\section{Preliminaries}\label{s2}

In this section, we collect some notations and notions that will be used throughout this paper.

\subsection{Notations and spaces}\vs

Denote by $\R$ and $\mathbb{N}$ the sets of real numbers and nonnegative integers, respectively. Let $\R_+=\{s\in\R:s\geq 0\}$. For any positive integer $n$, $\R^n$ denotes the $n$-dimensional Euclidean space, $\R_+^n$ the nonnegative orthant of $\R^n$, and $\R^{n\times n}$ the space of all real $n\times n$ matrices. For $x\in\R^n$, $|x|$ denotes the Euclidean norm, while for $A\in\R^{n\times n}$, $|A|$ denotes the matrix norm induced by the Euclidean norm.

For $1\leq p\leq +\infty$, $L^p(\R_+)$ denotes the usual Lebesgue space of real-valued measurable functions on $\R_+$, and $L_{\mathrm{loc}}^p(\R_+)$ denotes the corresponding local space. We further let
$L_{+}^p(\R_+)$ and $L_{\mathrm{loc},+}^p(\R_+)$ denote the sets of nonnegative functions in $L^{p}(\R_+)$ and $L^{p}_{\mathrm{loc}}(\R_+)$, respectively.

We set
\bes
\mathcal{U}:=L_{\mathrm{loc}}^{\infty}(\R_+),\hs \mathcal{U}_+:=L_{\mathrm{loc},+}^{\infty}(\R_+).
\ees
Let $m\geq 1$ be an integer. For $v\in \mathcal{U}^m$ and an interval $I\subset \R_+$, let $v_{I}:I\ra\R^m$ denote the restriction of $v$ to $I$, i.e., $v_{I}(t):=v(t)$ for $t\in I$. Moreover, we set
\bes|v_I|:=\operatorname{ess\,sup}_{t\in I}|v(t)|.\ees

For a metric space $X$, let $C(X)$ denote the set of continuous real-valued functions on $X$, and let $C_+(X)$ denote its subset consisting of nonnegative functions. In particular, for systems  \eqref{e:1.1} and \eqref{e:1.2}, set
\be\label{e:cC}
\mcC=C([-r,0]),\hs \cC_+=C_+([-r,0]),
\ee
where $r\geq 0$ is the constant appearing in the two systems. As usual, $\cC$ is equipped with the supremum norm $\|\.\|_{\cC}$. 

\subsection{Some stability notions}\vs
We recall the relevant stability notions from \cite{CKPW,CKPW2}.

A function $\a:\R_+\ra\R_+$ is said to belong to {\em class $\mathcal{N}$} if it is continuous, nondecreasing, and satisfies $\a(0)=0$; it belongs to {\em class $\mathcal{K}$} if it is continuous, increasing, and satisfies $\a(0)=0$. A continuous function $\beta:\R_+^2\ra\R_+$ is said to be of {\em class $\mathcal{KL}$} if
$\beta(\.,t)\in\mathcal{K}$ for each fixed $t\geq 0$, while $\beta(s,\.)$ is nonincreasing and satisfies $\lim_{t\ra+\infty} \beta(s,t)=0$ for each fixed $s\geq 0$.

Set
$\mcC^n=C([-r,0];\R^n)$, equipped with the supremum norm $\|\.\|_{\mcC^n}$. Let $F: \R_+\X\mcC^n\X\R^m\ra \R^n$ be a mapping satisfying $F(t,0,0)=0$ for all $t\geq 0$.
Consider the system
\be\label{e:2.1}
      \dot{x}(t)=F(t,x_t,u(t)),\Hs t>0,\ee
subject to the initial condition
\be\label{e:2.1i}
x(s)=\phi(s),\Hs s\in[-r,0].
\ee
Here, $x(t)\in\R^n$ is the state, $u:\R_+\ra \R^m$ represents an external input, and $x_t\in\mcC^n$ denotes the history segment defined by \bes
x_t(s)=x(t+s),\Hs s\in[-r,0].\ees

Assume that, for every $\phi\in\mcC^n$ and $u\in \mathcal{U}^m$, the system \eqref{e:2.1} subject to \eqref{e:2.1i} admits a unique global solution $x(\cdot):=x(\cdot;\phi,u)$ defined on $[-r,+\8)$.

\begin{definition}\label{d:iss}
System \eqref{e:2.1} is said to be {\em input-to-state stable} (ISS) if there exist $\beta\in\mathcal{KL}$ and $\mu\in\mathcal{N}$ such that, for every $\phi\in\mcC^n$ and $u\in \mathcal{U}^m$,
\bes\label{e:iss}
|x(t;\phi,u)|\leq \beta(\|\phi\|_{\mcC^n},t)+\mu(|u_{[0,t]}|),\Hs \forall t\geq 0.
\ees
The function $\mu$ is called an ISS gain.

System \eqref{e:2.1} is said to be {\em exponentially input-to-state stable} (exp-ISS) if the comparison function $\beta$ can be chosen in the form
\bes \beta(s,t)=M se^{-\lam t},\Hs s,t\in\R_+
\ees for some positive constants $M$ and $\lam$.
It is said to be {\em exp-ISS with linear gain} if, in addition, the corresponding gain $\mu$ can be chosen as $\mu(s)=\mu_0s$ for some constant $\mu_0\geq 0$.
\end{definition}

\begin{definition}
System \eqref{e:2.1} is said to possess the {\em converging input-converging state} (CICS) property if, for every $\phi\in\mcC^n$ and every $u\in \mathcal{U}^m$ satisfying $\lim_{t\ra+\infty}|u(t)|=0$, the corresponding solution satisfies $\lim_{t\ra+\infty}|x(t;\phi,u)|=0$.
\end{definition}

When $u(t)\equiv 0$, system \eqref{e:2.1} reduces to
\be\label{e:2.2}
\dot{x}(t)=F(t,x_t,0),\Hs t>0.
\ee
Since $F(t,0,0)=0$ for all $t\geq 0$, the origin is an equilibrium of system \eqref{e:2.2}.

\begin{definition} The origin of system \eqref{e:2.2} is said to be {\em globally asymptotically stable} (GAS) if there exists $\beta\in\mathcal{KL}$ such that for every $\phi\in\mcC^n$, the corresponding solution of \eqref{e:2.2} satisfies
\bes
|x(t;\phi,0)|\leq\beta(\|\phi\|_{\mcC^n},t),\Hs \forall t\geq 0.
\ees
It is said to be {\em globally exponentially stable} (GES) if the function $\beta$ in the above estimate can be chosen in the form
\bes
\beta(s,t)=Mse^{-\lambda t},\Hs s,t\in\mathbb{R}_+,
\ees
for some constants $M\geq 1$ and $\lam>0$.
\end{definition}

Note that when $u(t)\equiv 0$, ISS and exp-ISS reduce to GAS and GES, respectively.

\section{A Uniform Decay Estimate for Integral Inequality \eqref{e:1.2}}\label{s:2}

For convenience, a nonnegative continuous function $y$  on $[-r,+\8)$ that satisfies \eqref{e:1.2} will be called a {\em solution} of \eqref{e:1.2}. Given $\phi\in\cC_+$, denote by $\mathcal{S}(\phi)$ the set of all solutions of \eqref{e:1.2} with initial condition $y_0=\phi$.

Let $\kp$ be the number in \eqref{e:Kc}.
Our main result in this section is summarized in the following theorem.
\begin{theorem}\label{th:e}
Assume $E(t,s)$ and $K(t,s)$ satisfy \eqref{e:Kc} and \eqref{e:Ec}. Suppose $\kp<1$. Then there exist $C, \nu, \lam>0$ such that for all  $\phi\in\cC_+$ and $y\in\cS(\phi)$,
\bes
\|y_t\|_{\mcC}\leq C\|\phi\|_{\mcC}e^{-\lam t}+\nu\sup_{s\in[0,t]}\rho(s),\Hs t\geq 0.
\ees
\end{theorem}

\br In the special case where $\rho(t)\equiv \rho$ is a constant, the above result solves the open question posed in \cite[Remark 1.6]{LLJ}.

It is worth mentioning that the assumption $\kp<1$ in Theorem \ref{th:e} is optimal in the sense that if $\kp\geq 1$ then the conclusion can fail to be true; see \cite[Remark 1.5]{LLJ}.
\er

To prove Theorem \ref{th:e}, we begin with a boundedness result which may be of independent interest.
\subsection{A boundedness lemma}

\begin{lemma}\label{th:1.1} Assume $E(t,s)$ and $K(t,s)$ satisfy \eqref{e:Kc}. Suppose $\kp<1$.
 Then
\be\label{e9}
\|y_t\|_{\cC}\leq c_0\|\phi\|_{\cC}+\zeta\sup_{s\in[0,t]}\rho(s),\Hs t\geq 0
\ee
for all  $\phi\in\cC_+$ and $y\in\cS(\phi)$, where
\be\label{e:pd}
 c_0=\max(\vt/(1-\kp),1),\hs \zeta={1}/{(1-\kp)}.
\ee
\end{lemma}
\vs
\noindent{\bf Proof.}\,\, Let $\phi\in\cC_+$, and $y\in\cS(\phi)$. We first prove a weaker conclusion:
\be\label{e:yb}
y(t)\leq c_0'(\|\phi\|_{\cC}+1)+\zeta\sup_{s\in[0,t]}\rho(s),\Hs t\geq0,
\ee
where $c_0'=c_0+1$. We argue by contradiction and suppose that \eqref{e:yb} was false. 
Then noticing that
\bes
y(0)-\zeta\rho(0)< c_0'(\|\phi\|_{\mcC}+1),
\ees
by the continuity of $y$ and $\rho$ there would exist $\tau>0$ such that
\be\label{e:2.4}
y(t)-\zeta\sup_{s\in[0,t]}\rho(s)\leq  c_0'(\|\phi\|_{\cC}+1)\,\,\,( t<\tau),\hs y(\tau)-\zeta\sup_{s\in[0,\tau]}\rho(s)=c_0'(\|\phi\|_{\cC}+1).
\ee
By \eqref{e:1.2} and the second equation in \eqref{e:2.4} we deduce that
\bes
\begin{aligned}
c_0'(\|\phi\|_{\cC}+1)+\zeta\sup_{s\in[0,\tau]}\rho(s)&=y(\tau)\\
&\leq \vt\|\phi\|_{\cC}+\int_0^{\tau}K(\tau,s)\|y_s\|_{\cC}\,ds+\sup_{s\in[0,\tau]}\rho(s)\\
&\leq \vt(\|\phi\|_{\cC}+1)+\kp\(c_0'(\|\phi\|_{\cC}+1)+\zeta\sup_{s\in[0,\tau]}\rho(s)\)+\sup_{s\in[0,\tau]}\rho(s)\\
&\leq (\vt+\kp c_0')(\|\phi\|_{\cC}+1)+(\kp\zeta+1)\sup_{s\in[0,\tau]}\rho(s).
\end{aligned}
\ees
Since $\kp\zeta+1=\zeta$ (by the definition of $\zeta$), it follows that $c_0'\leq \vt+\kp c_0'$, and hence
\bes
c_0'\leq \frac{\vt}{1-\kp}\leq c_0,
\ees
which leads to a  contradiction and justifies \eqref{e:yb}.
\vs

Now we define  \bes
M(t)=\|y_t\|_{\mcC}-\zeta\sup_{s\in[0,t]}\rho(s),\Hs t\geq 0.\ees
To prove \eqref{e9} we need to show that
\be\label{e:2.8}
M(t)\leq c_0\|\phi\|_{\mcC},\Hs t\geq0.
\ee
For this purpose,  let $N_\ve=\sup_{t\geq 0}M(t)/(\|\phi\|_{\cC}+\ve)$ ($\ve>0$), that is,
\be\label{e:2.9}\sup_{t\geq 0}M(t)=N_{\ve}(\|\phi\|_{\cC}+\ve).\ee We  check that
\be\label{e:3.3}N_{\ve}\leq c_0,\Hs \A\,\ve>0,\ee
from which the conclusion \eqref{e:2.8} then immediately follows  by setting $\ve\ra0$.
\vs

For any $\delta>0$, we can pick a $t_\de\geq 0$ such that
\be\label{e:2.5}
M(t_\de)>\sup_{t\geq 0}M(t)-\delta.
\ee
Pick an $\eta_\de\in[t_\de-r,t_\de]$ such that
\bes
\|y_{t_\de}\|_{\cC}=y(\eta_\de).
\ees
(Such an $\eta_\de$  is available since $y$ is continuous.)
Now two cases may occur.\vs
Case 1). \,There is a sequence $\de_n\ra 0$ such that $\eta_{\de_n}\leq 0$ for all $n$. When this occurs,
by \eqref{e:2.5} and the definition of $M(t)$, we have
\bes
\sup_{t\geq 0}M(t)<\|y_{t_{\de_n}}\|_{\mcC}-\zeta\sup_{s\in[0,t_{\de_n}]}\rho(s)+\de_n\leq y(\eta_{\de_n})+\de_n \leq \|\phi\|_\cC+\de_n.
\ees
Letting $n\ra\8$, one finds that $\sup_{t\geq 0}M(t)\leq \|\phi\|_\cC$. Hence \eqref{e:3.3} readily holds true with $N_\ve\leq 1\leq c_0$.
\vs
Case 2). \,There is a $\de_0>0$ such that $\eta_\de>0$ for all $\de<\de_0$. In such a  case we have for  $\de<\de_0$ that
\be\label{e:2.7}
\begin{aligned}
y(\eta_\de)-\zeta\sup_{s\in[0,\eta_\de]}\rho(s)&\geq y(\eta_\de)-\zeta\sup_{s\in[0,t_\de]}\rho(s)\\
&=\|y_{t_\de}\|_\cC-\zeta\sup_{s\in[0,t_\de]}\rho(s)=M(t_\de)\\
&>\sup_ {t\geq 0}M(t)-\de.
\end{aligned}
\ee
Thus for each fixed  $\ve>0$, by \eqref{e:2.9}, \eqref{e:2.7} and \eqref{e:1.2} we obtain that
\bes
\begin{aligned}
N_{\ve}(\|\phi\|_{\cC}+\ve)-\de+\zeta\sup_{s\in[0,\eta_\de]}\rho(s)<y(\eta_\de)&\leq \vt\|\phi\|_{\cC}+\int_0^{\eta_\de}K(\eta_\de,s)\|y_s\|_{\cC}\,ds+\sup_{s\in[0,\eta_\de]}\rho(s)\\
&\leq \vt\|\phi\|_{\cC}+\kp\sup_{t\in[0,\eta_\de]}\|y_t\|_{\cC}+\sup_{s\in[0,\eta_\de]}\rho(s)\\
&\leq \vt\|\phi\|_{\cC}+\kp\sup_{t\in[0,\eta_\de]}M(t)+\kp\zeta\sup_{s\in[0,\eta_\de]}\rho(s)+\sup_{s\in[0,\eta_\de]}\rho(s)\\
&\leq \vt(\|\phi\|_{\cC}+\ve)+\kp N_{\ve}(\|\phi\|_{\cC}+\ve)+(\kp\zeta+1)\sup_{s\in[0,\eta_\de]}\rho(s).
\end{aligned}
\ees
Since $\kp\zeta+1=\zeta$, it follows from the above inequality that
\bes
N_{\ve}(\|\phi\|_{\cC}+\ve)-\de< (\vt+\kp N_{\ve})(\|\phi\|_{\cC}+\ve).
\ees
Letting $\de\ra0$, we obtain $N_{\ve}\leq \vt+\kp N_{\ve}$, and hence
\bes N_{\ve}\leq {\vt}/{(1-\kp)}\leq c_0,\ees
which verifies the validity of \eqref{e:3.3} and completes the  proof of the lemma.
 $\square$
\Vs
\subsection{Proof of Theorem \ref{th:e}}\vs
We are now in a position to prove Theorem \ref{th:e}. The argument is based on a new iteration technique different from the corresponding one in \cite{LLJ}.

\Vs
\noindent{\bf Proof of Theorem \ref{th:e}.}\,\, Take an  $\ve>0$ with $\kp+\ve<1$. 
By \eqref{e:Ec}, there exists $T_{\ve}>0$ such that
\be\label{e:ve}
E(t+s,s)\leq \ve,\Hs t\geq T_{\ve},\,\,s\geq 0.
\ee
Define a sequence $\{T_n\}_{n\geq 0}$ as follows:
\bes
T_0=0,\hs T_{n+1}=T_n+(T_{\ve}+r+1),\Hs n\in\mathbb{N}.
\ees
Then for each $n\geq 0$ and  $t\geq T_{n+1}$, we have \bes t-r\geq T_{n+1}-r=T_n+T_{\ve}+1>T_n.\ees

Fix any $T\geq 0$. Then there exists an integer $m=m(T)\geq0$ such that \be\label{e:NT} T_{m}\leq T< T_{m+1}.\ee
For each $0\leq n\leq m$, define
\bes
M_n=\sup_{T_n\leq t\leq T}\|y_t\|_{\mcC}.
\ees
If $m>0$, then for $0\leq n\leq m-1$,
\bes
\tau_{n}:=T_{n+1}-T_{\ve}-r=T_n+1\in (T_n, T_{n+1}).
\ees
Note that $t-\tau_n\geq T_{\ve}$ whenever $t\geq T_{n+1}-r$.
\vs
For each fixed $n$ with $0\leq n\leq m-1$, using \eqref{e:1.2}, \eqref{e:Kc}, and \eqref{e:ve} we deduce that  
\be\label{e:ubd}
\begin{aligned}
y(t)&\leq E(t,\tau_{n})\|y_{\tau_{n}}\|_{\mcC}+\int_{\tau_{n}}^{t}K(t,s)\|y_s\|_{\mcC} \,ds+\sup_{s\in[\tau_n,t]}\rho(s)\\
&\leq (\ve+\kp)M_n+\sup_{s\in[0,T]}\rho(s)\\
&=\sigma M_n+\sup_{s\in[0,T]}\rho(s),\hs t\in[T_{n+1}-r,T],
\end{aligned}
\ee
where  $\sigma=\kp+\ve$. This implies that
\bes
\|y_t\|_{\mcC}\leq \sigma M_n+\sup_{s\in[0,T]}\rho(s),\Hs t\in[T_{n+1},T].
\ees
Thus by the definition of $M_{n}$ we  have
\bes
M_{n+1}\leq \sigma M_n+\sup_{s\in[0,T]}\rho(s).
\ees
Consequently,
\be\label{e:2.11}
\begin{aligned}
M_{m}&\leq \sigma^{m} M_0+\sum_{k=0}^{m-1}\sigma^{k}\sup_{s\in[0,T]}\rho(s)\leq \sigma^{m} M_0+\frac{1}{1-\sigma}\sup_{s\in[0,T]}\rho(s).
\end{aligned}
\ee
Thanks to Lemma \ref{th:1.1}, we  have $M_0\leq c_0\|\phi\|_{\mcC}+\zeta\sup_{s\in[0,T]}\rho(s)$. Substituting this into \eqref{e:2.11} yields
\bes
\begin{aligned}
M_{m}\leq c_0\sigma^{m}\|\phi\|_{\mcC}+\nu\sup_{s\in[0,T]}\rho(s),
\end{aligned}
\ees
where $\nu=\zeta+1/(1-\sigma)$.
\vs

By the definition of $\{T_n\}_{n\geq 0}$ we have
\be\label{e:Tn}
T_{n}=n(1+r+T_{\ve}),\Hs n\geq 0.
\ee
Set \bes
\lam:=-(\ln\sigma)/(1+r+T_{\ve}).
\ees
Since $\sigma<1$, it is clear that $\lam>0$.
If $m>0$, then it follows from \eqref{e:NT} and \eqref{e:Tn} that
\bes
T< T_{m+1}=(m+1)(1+r+T_{\ve}),
\ees
which yields
\bes
m> \frac{T}{(1+r+T_{\ve})}-1.
\ees
Therefore
\be\label{e:yT}
\begin{aligned}
\|y_T\|_{\mcC}\leq \sup_{t\in[T_{m},T]}\|y_t\|_{\mcC}=M_{m}
&\leq c_0\sigma^{m}\|\phi\|_{\mcC}+\nu\sup_{s\in[0,T]}\rho(s)\\
&\leq c_0 \sigma^{\frac{T}{(1+r+T_{\ve})}-1}\|\phi\|_{\mcC}+\nu\sup_{s\in[0,T]}\rho(s)\\
&={c_0}\sigma^{-1}e^{-\lam T}\|\phi\|_{\mcC}+\nu\sup_{s\in[0,T]}\rho(s).
\end{aligned}
\ee
On the other hand, for $m=0$,  by Lemma \ref{th:1.1} we have
\be\label{e:yT2}
\begin{aligned}
\|y_T\|_{\mcC}\leq \sup_{0\leq t\leq T}\|y_t\|_{\mcC}=M_0&\leq c_0\|\phi\|_{\mcC}+\zeta\sup_{s\in[0,T]}\rho(s)\\
&\leq c_0 e^{\lam T_1}e^{-\lam T}\|\phi\|_{\mcC}+\zeta\sup_{s\in[0,T]}\rho(s)\\
&\leq c_0 e^{\lam T_1}e^{-\lam T}\|\phi\|_{\mcC}+\nu\sup_{s\in[0,T]}\rho(s).
\end{aligned}
\ee
Set $C=\max\{c_0 e^{\lam T_1},c_0\sigma^{-1}\}$. Since $T_1=T_\ve+r+1$ is independent of $T$, so is the constant  $C$.

\vs
Combining the estimates \eqref{e:yT} and \eqref{e:yT2}, we obtain the desired estimate for all $T\geq 0$. This completes the proof of the main result.  $\square$


\section{Uniform Decay Estimates for the Halanay-type Inequality \eqref{e:1.1}}\label{s3}
In this section we revisit the Halanay-type inequality \eqref{e:1.1} which has already been studied by many authors in the literature. Our purpose is to establish  some new results under more general and weaker hypotheses that can be easily verified.

 \subsection{Main results}
 \vs
We impose the following condition on the coefficient function $a(t)$ in \eqref{e:1.1}:
\vs
\noindent{\bf (H0)} There exist constants $\a>0$ and $\beta\geq 0$ such that
\bes
\int_{s}^{t} a(\tau)\,d\tau\geq \a(t-s)-\beta,\Hs \forall\, t\geq s\geq 0.
\ees
A typical  example satisfying this requirement is the function
\bes a(t)=\a+p(t)\hs(\mb{$a(t)=\frac{1}{2}+\sin \w t$, \,for example}),\ees
where $\a>0$ is a constant, and $p(t)$ is a $T$-periodic function with
$\int_0^{T}p(\sigma) d\sigma \geq 0.
$
For the sake of simplicity in statement, in what follows we simply extend each $u\in L_{\mathrm{loc},+}^1(\R_+)$ to a function on $\R$ by setting
\bes
u(t)=0,\Hs t< 0,
\ees
and hence
\bes
\int_{\tau}^t u(s)\,ds=\int_0^t u(s)\,ds\,\hs \mb{if }\,\tau<0\leq t.
\ees
\vs
Given $\phi\in\cC_+$ and $u\in L_{\mathrm{loc},+}^1(\R_+)$, a {\em solution} of \eqref{e:1.1} with initial condition $y_0=\phi$ is a continuous function $y:[-r,+\infty)\ra\R_+$ that is locally absolutely continuous on $\R_+$ and satisfies \eqref{e:1.1} almost everywhere on $\R_+$. We denote by $\mathcal{S}(\phi,u)$ the set of all such solutions. 
 Set
\be\label{e:4.7}E(t,s)=e^{-\int_{s}^{t} a(\tau)\,d\tau},\Hs  K(t,s)=b(s)E(t,s).\ee

\begin{theorem}\label{th:ii} 
Assume that {\bf (H0)} holds and that
\be\label{e:kp}
\kp:=\sup_{t\geq 0}\int_{0}^{t} K(t,s)\,ds<1.
\ee
Then there exist constants $C_1,C_2,\lam>0$ such that for any $\theta\in[0,1]$, we have
\be\label{e:yt1}
\|y_t\|_{\mcC}\leq C_1\(\|\phi\|_{\mcC}+\sup_{\tau\in[0,\theta t]}\int_{\tau-1}^{\tau}u(s)\,ds\)e^{-\lam(1-\theta) t}+C_2\sup_{\tau\in[\theta t,t]}\int_{\tau-1}^{\tau}u(s)\,ds,\Hs t\geq 0
\ee
for all $\phi\in\mcC_+$, $u\in L_{\mathrm{loc},+}^1(\R_+)$ and $y\in \cS(\phi,u)$.
\end{theorem}
\vs
\br\label{r:4.1} Taking $\theta=0,1$ in \eqref{e:yt1}, the estimate  reduces respectively to
\be\label{e:4.3}
\|y_t\|_{\mcC}\leq C_1 \|\phi\|_{\mcC}e^{-\lam  t}+C_2\sup_{\tau \in[0,t]}\int_{\tau-1}^{\tau}u(s)\,ds,\Hs t\geq 0
\ee
and
\be\label{e:4.4}
\|y_t\|_{\mcC}\leq C_3\(\|\phi\|_{\mcC}+\sup_{\tau\in[0,t]}\int_{\tau-1}^{\tau}u(s)\,ds\),\Hs t\geq 0,
\ee
where $C_3=C_1+C_2$.
\er

\br\label{r:4.2}In case  $\sup_{\tau\in\R_+}\int_{\tau-1}^{\tau}u(s)ds<\8$,  \eqref{e:4.3} implies that
\be\label{e:4.5}
\|y_t\|_{\mcC}\leq C_1 \|\phi\|_{\mcC}e^{-\lam  t}+C_2\sup_{\tau\in\R_+}\int_{\tau-1}^{\tau}u(s)\,ds,\Hs t\geq 0.
\ee In particular, if $u\in L^{\infty}_{+}(\R_+)$, then we have
\be\label{e:4.6}
\|y_t\|_{\mcC}\leq C_1 \|\phi\|_{\mcC}e^{-\lam  t}+C_2\|u\|_{L^\8},\Hs t\geq 0,
\ee
where $\|\cdot\|_{L^{\8}}$ denotes the usual norm on $L^{\infty}(\R_+)$.
\er

\begin{remark}\label{r:4.3}
If $u$ satisfies
\bes
\lim_{t\ra+\infty}\int_{t-1}^{t}u(s)\,ds=0,
\ees
then taking $\theta=1/2$ in \eqref{e:yt1}, it can be easily seen that $\lim_{t\ra+\infty}\|y_t\|_{\mcC}=0$
in a uniform manner with respect to $\phi$ in any  bounded set  $B\subset \mcC_+$.
\end{remark}
\begin{remark}\label{r:bd}
In \cite{CH,DHKS,DHS,Wen,ZXL}, the Halanay-type inequality \eqref{e:1.1} was studied in the following two cases, where $u$ is either a bounded continuous function or a locally essentially bounded measurable function: (i) \,There exist constants $a_0>0$ and $0<q<1$ such that
\bes a(t)\ge a_0>0,\hs 0< b(t)\leq qa(t),\Hs t\geq 0;\ees
(ii) \,$a(t)$ and $b(t)$  are bounded positive functions on $\R_+$ and satisfy
\bes\label{e:abc}
a(t)-b(t)\geq \delta>0,\Hs t\geq 0.
\ees
In both cases one trivially checks that
\bes\label{e:etsuc}
\int_{s}^{t} a(\tau)\,d\tau \geq a_{1}(t-s),\Hs \A\,t\geq s\geq 0,
\ees where $a_1:=\min\{a_0,\de\}$. Hence $a(t)$ satisfies  condition {\bf (H0)}.

In case (i), since $0<b(t)\leq qa(t)$, we have
\bes
\begin{aligned}
\kp:=\sup_{t\geq 0}\int_0^t b(s)e^{-\int_s^t a(\tau)\,d\tau}\,ds
&\leq \sup_{t\geq 0}\int_{0}^{t} qa(s)e^{-\int_s^t a(\tau)\,d\tau}\,ds\\
&= q \sup_{t\geq 0}(1-e^{-\int_0^t a(\tau)\,d\tau})\leq q <1.
\end{aligned}
\ees
And in case (ii), since $a(t)$ and $b(t)$ are bounded and satisfy $a(t)-b(t)\geq \delta$, we find  that
\bes
q:=\sup_{t\geq 0}(b(t)/a(t))<1.
\ees Thus once again we have $\kp<1$.
Therefore we see that Theorem \ref{th:ii} applies to these two commonly used settings and yields the corresponding uniform exponential decay estimates.
\end{remark}
\vs
\subsection{\bf Proof of Theorem \ref{th:ii}.}\,\,
We now  prove our main result in this section by applying Theorem \ref{th:e}.\Vs
\noindent{\bf Proof of Theorem \ref{th:ii}.} \,Let $E(t,s)$ and $K(t,s)$ be as defined in \eqref{e:4.7}. For any $t\geq t_0\geq 0$, multiplying both sides of \eqref{e:1.1} by $E(t,t_0)^{-1}$, we obtain
\bes
\frac{d}{dt}(E(t,t_0)^{-1}y(t))\leq b(t)\|y_t\|_{\mcC}E(t,t_0)^{-1}+u(t)E(t,t_0)^{-1}.
\ees
Integrating the above inequality from $t_0$ to $t$ yields
\bes
\begin{aligned}
y(t)&\leq y(t_0)E(t,t_0)+\int_{t_0}^{t} b(s)E(t,s)\|y_s\|_{\mcC}\,ds+\int_{t_0}^t E(t,s)u(s)\,ds\\
&\leq \|y_{t_0}\|_{\mcC}E(t,t_0)+\int_{t_0}^{t} K(t,s)\|y_s\|_{\mcC}\,ds+\int_{t_0}^{t}E(t,s)u(s)\,ds.
\end{aligned}
\ees
Here we have used the identity $E(s,t_0)^{-1}E(t,t_0)=E(t,s)$.
For simplicity, let \bes
I_k=[t-k-1,t-k]\cap[t_0,t],\Hs k\geq 0.\ees Then clearly
$
[t_0,t]\subset\Cup_{k=0}^{\infty}I_k,
$
and hence
\bes
\begin{aligned}
\int_{t_0}^t E(t,s)u(s)\,ds&\leq (\mb{by {\bf (H0)}})\leq e^{\beta}\int_{t_0}^t e^{-\a(t-s)}u(s)\,ds\\
&\leq e^{\beta} \sum_{k=0}^{\8}\int_{I_k}e^{-\a(t-s)}u(s)\,ds\\
&\leq e^{\beta} \sum_{k=0}^{\8}e^{-\a k}\int_{I_k}u(s)\,ds\\
&\leq  e^{\beta}\sum_{k=0}^{\8} e^{-\a k}\sup_{\tau\in[t_0,t]}\int_{\tau-1}^{\tau}u(s)\,ds\\
&\leq \frac{e^{\beta}}{1-e^{-\a}}\sup_{\tau\in[t_0,t]}\int_{\tau-1}^{\tau}u(s)\,ds.
\end{aligned}
\ees
Consequently, for all $t\geq t_0\geq 0$, we have
\be\label{e:yt}
y(t)\leq \|y_{t_0}\|_{\mcC}E(t,t_0)+\int_{t_0}^{t}K(t,s)\|y_s\|_{\mcC}\,ds+\frac{e^{\beta}}{1-e^{-\a}}\sup_{\tau\in[t_0,t]}\int_{\tau-1}^{\tau}u(s)\,ds.
\ee
Since $u\in L^1_{\mathrm{loc},+}(\R_+)$, the function $t\mapsto \int_{t-1}^t u(s)\, ds$ is continuous on $\R_+$. Applying Lemma \ref{th:1.1} to \eqref{e:yt} we deduce that
\be\label{e:ytib}
\|y_t\|_{\cC}\leq c_0\|\phi\|_{\cC}+\frac{\zeta e^{\beta}}{1-e^{-\a}}\sup_{\tau\in [0,t]}\int_{\tau-1}^{\tau}u(s)\,ds,\Hs \forall\, t\geq 0,
\ee
where $c_0$ and $\zeta$ are defined in \eqref{e:pd}. The constant $\vt$ appearing in $c_0$ satisfies
\bes
\vt=\sup_{t\geq s\geq 0}E(t,s)=\sup_{t\geq s\geq 0}e^{-\int_{s}^{t}a(\tau)\,d\tau}\leq \mbox{(by ({\bf H0}))}\leq e^{\beta}.
\ees

For any $h\geq 0$ and $\theta\in[0,1]$, define
\bes
\~{E}(t,s)=E(t+\theta h,s+\theta h),\hs \~{K}(t,s)=K(t+\theta h,s+\theta h),
\ees
and let \bes
\~{y}(t)=y(t+\theta h),\hs \~{u}(t)=u(t+\theta h).
\ees
Then it is trivial to check that
\be\label{e:3.10}
\lim_{t\ra+\infty}\~{E}(t+s,s)=0
\ee
uniformly w.r.t. $s,h\in\R_+$ and $\theta\in[0,1]$, and
\be\label{e:3.11}
\~\vt:=\sup_{t\geq s\geq 0}\~{E}(t,s)\leq e^{\beta},\hs \~\kp:=\sup_{t\geq 0}\int_{0}^{t}\~{K}(t,s)\,ds\leq\kp<1.
\ee

Let $\~{y}_t$ denote the history segment of $\~{y}$ on $[-r,0]$.
It follows from \eqref{e:yt} that
\bes
\begin{aligned}
\~{y}(t)&\leq \|\~{y}_{t_0}\|_{\mathcal{C}}\~{E}(t,t_0)+\int_{t_0}^{t}\~{K}(t,s)\|\~{y}_s\|_{\cC}\,ds+\frac{e^{\beta}}{1-e^{-\alpha}}
\sup_{\tau\in[t_0,t]}\int_{\tau-1}^{\tau}\~{u}(s)\,ds,\Hs t\geq t_0\geq 0.
\end{aligned}
\ees
Therefore Theorem \ref{th:e} implies that there exist constants $M_1,M_2>0$ and $\lam>0$ such that
\be\label{e:3.12}
\|\~{y}_t\|_{\cC}\leq M_1\|\~{y}_0\|_{\cC}e^{-\lam t}+M_2\sup_{\tau\in[0,t]}\int_{\tau-1}^{\tau}\~{u}(s)\,ds,\Hs \forall\, t\geq 0.
\ee
Furthermore, by virtue of \eqref{e:3.10} and \eqref{e:3.11}, it can be easily seen from the proof of Theorem \ref{th:e} that the constants in \eqref{e:3.12} can be chosen independent of $\theta$ and $h$.

We infer from  \eqref{e:ytib} that
\bes
\|\~{y}_0\|_{\cC}=\|{y}_{\theta h}\|_{\cC}\leq c_0\|\phi\|_{\mcC}+\frac{\zeta e^{\beta}}{1-e^{-\a}}\sup_{\tau\in[0,\theta h]}\int_{\tau-1}^{\tau}u(s)\,ds.
\ees
Substituting this into \eqref{e:3.12} yields
\be\label{e:3.13}
\|\~{y}_t\|_{\cC}\leq M_3\(\|\phi\|_{\mcC}+\sup_{\tau\in[0,\theta h]}\int_{\tau-1}^{\tau}u(s)\,ds\)e^{-\lam t}+M_2\sup_{\tau\in[0,t]}\int_{\tau-1}^{\tau}\~{u}(s)\,ds,\Hs t\geq 0.
\ee
where $M_3=M_1\max\{c_0,\,\zeta e^\b/(1-e^{-\a})\}$. Since all the constants  in \eqref{e:3.13} are independent of $t,h\geq 0$ and $\theta\in[0,1]$, taking $t=(1-\theta) h$ we get
\bes
\begin{aligned}
\|y_h\|_{\mcC}&\leq M_3\(\|{\phi}\|_{\cC}+\sup_{\tau\in[0,\theta h]}\int_{\tau-1}^{\tau} u(s)\,ds\)e^{-\lam (1-\theta) h}+M_2\sup_{\tau\in[0,(1-\theta) h]}\int_{\tau-1}^{\tau}\~{u}(s)\,ds\\
&\leq M_3\(\|{\phi}\|_{\cC}+\sup_{\tau\in[0,\theta h]}\int_{\tau-1}^{\tau} u(s)\,ds\)e^{-\lam (1-\theta) h}+M_2\sup_{\tau\in[\theta h,h]}\int_{\tau-1}^{\tau} u(s)\,ds.
\end{aligned}
\ees
Since $h\geq 0$ is arbitrary, this completes the proof of the theorem.  $\square$

\section{Stability Analysis of a General Mackey-Glass Model with External Input}\label{s:4.2}
\vs
In this section, we 
consider the following general Mackey-Glass model:
\be\label{e:MG}
\frac{dx(t)}{dt}=-a(t)x(t)+b(t)\frac{x(t-r(t))}{1+x^{n}(t-g(t))}+u(t),\Hs t\geq 0,
\ee
where $a,b\in C(\R_+)$, $n>0$ is a fixed number, $r(t)$ and $g(t)$ are continuous time-varying delays, and  $u\in L_{\mathrm{loc},+}^1(\R_+)$ represents an external input. We assume that
\be\label{e:4.1}
0\leq r(t),\,g(t)\leq r,\Hs t\geq 0
\ee
for some $r>0$ and that $b(t)\geq 0$ for all $t\geq 0$.

This consideration was motivated by a recent work \cite{TYX}, in which the special case of the system where
\be\label{e:4.0}
 a(t)=\beta(t),\hs b(t)=q\beta(t),\hs u(t)\equiv 0
\ee
was studied. The global asymptotic stability of the origin was established under the hypotheses $q\leq 1$ and
\be\label{e:4.2}
\beta(t)\geq \beta_*>0,\Hs t\geq 0.
\ee

Our main purpose here is to treat the  general situation and establish a new stability result  under weaker hypotheses which even permit  $a(t)$ to change sign on $\R_+$.

\vs
We are now ready to state our main result. Let $\cC_+$ be as defined in \eqref{e:cC}. For each initial value
$\phi\in\cC_+$ and each input $u\in L_{\mathrm{loc},+}^1(\R_+)$, system \eqref{e:MG} admits a nonnegative solution $x(t):=x(t;\phi,u)$ on $[-r,+\8)$ by a standard argument; see, e.g., \cite{Jack,TYX}.
\vs
\begin{theorem}\label{th:mgth}
Assume that $a$ fulfills hypothesis {\bf (H0)} and that
\be\label{e:4.8}
\sup_{t\geq 0}\int_{0}^{t} b(s)E(t,s)\,ds<1,\hs \mb{where }\,E(t,s)=e^{-\int_s^t a(\tau)\,d\tau}.
\ee
Then there exist positive constants $C_1,C_2,\lam$ such that for all $\theta\in [0,1]$, $\phi\in\cC_+$ and $u\in L_{\mathrm{loc},+}^1(\R_+)$,
\be\label{e:mgiss}
\|x_t\|_{\cC}\leq C_1\(\|\phi\|_{\mcC}+\sup_{\tau\in[0,\theta t]}\int_{\tau-1}^\tau u(s)\,ds\) e^{-\lam(1-\theta) t}+C_2\sup_{\tau\in[\theta t,t]}\int_{\tau-1}^\tau u(s)\,ds,\Hs t\geq 0.
\ee
\end{theorem}
\noindent{\bf Proof.} Since each solution $x(t)$ of \eqref{e:MG} is nonnegative, we have
\bes
b(t)\frac{x(t-r(t))}{1+x^n(t-g(t))}\leq b(t)\|x_t\|_{\cC}.
\ees
Therefore, it follows from \eqref{e:MG} that
\bes\label{e:img}
\dot{x}(t)\leq -a(t)x(t)+b(t)\|x_t\|_{\cC}+u(t),\Hs \forall\, t\geq 0.
\ees
Applying Theorem \ref{th:ii} to the above inequality immediately yields the desired estimate.
  $\Box$

\br
Theorem \ref{th:mgth} establishes an explicit ISS-type estimate for every nonnegative solution of the Mackey-Glass model \eqref{e:MG} with input $u\in L_{\mathrm{loc},+}^1(\R_+)$. If $\sup_{\tau\in\R_+}\int_{\tau-1}^\tau u(s)\,ds<\infty$, then this estimate implies the boundedness of the corresponding state. If $u\in L_{\mathrm{loc},+}^{\8}(\R_+)$, setting $\theta=0$ in \eqref{e:mgiss} yields an exp-ISS estimate with a linear gain on $\cC_+$ (see Definition \ref{d:iss}). Moreover, for any $\theta\in[0,1]$, estimate \eqref{e:mgiss} separates the input contribution into two parts, characterized by the suprema of $\int_{\tau-1}^{\tau}u(s)\,ds$ over $\tau\in[0,\theta t]$ and $\tau\in[\theta t,t]$, respectively. To the best of our knowledge, this type of estimate is new.

Furthermore, if the input satisfies $\lim_{t\ra+\infty}\int_{t-1}^t u(s)\,ds=0$, then it follows from \eqref{e:mgiss} with $\theta=1/2$ that $\|x_t\|_{\mcC}\ra 0$ as $t\ra+\infty$. This integral condition is weaker than $\lim_{t\ra+\infty}|u(t)|=0$ and allows locally integrable inputs that do not converge to zero. Consequently, the standard CICS property on $\cC_+$ for inputs in $L_{\mathrm{loc},+}^{\infty}(\R_+)$ is recovered as a special case.
\er
\br
In \cite{TYX}, the author considered the special case mentioned above. Note that under the hypotheses in \eqref{e:4.0}-\eqref{e:4.2}, one trivially has $\int_s^t \beta(\tau)\,d\tau\geq \beta_*(t-s)$ for all $t\geq s\geq 0$,
 and hence the assumption {\bf (H0)} is fulfilled. A simple calculation yields
\bes
\begin{aligned}
\kp&:=\sup_{t\geq 0}q\int_0^t \beta(s)e^{-\int_s^t \beta(\tau)\,d\tau}ds=q\sup_{t\geq 0}\(1-e^{-\int_0^t\beta(\tau)\,d\tau}\)=q.
\end{aligned}
\ees
Hence $\kp<1$ is equivalent to $q<1$. Thus in case $q<1$ our result significantly generalizes and   strengthens the corresponding one in \cite{TYX}.
\er
\vs

\section{A Mass-spring-damper Model with a History-Dependent Force and External Input}\label{s:4.3}
Motivated by the works in  \cite{FMH,LY,WHWS,ZCCZ}, in this present one we consider the stability of the following variable-coefficient MSD model:
\be\label{e:MSD}
m\ddot{x}(t)+c(t)\dot{x}(t)+k(t)x(t)+F(t,x_t,\dot{x}_t)=w(t),
\ee
where $x(t),\dot{x}(t),\ddot{x}(t)\in\R$ denote the position, velocity, and acceleration of the system at time $t$, respectively. The parameter $m>0$ represents the mass, while $c(t)$ and $k(t)$ denote the time-varying damping and stiffness coefficients, respectively. Let $r>0$ and $\cC$ be defined as in \eqref{e:cC}. For $t\geq 0$, the history segments $x_t,\dot{x}_t\in \cC$ are given by
\bes
x_t(s)=x(t+s),\hs \dot{x}_t(s)=\dot{x}(t+s),\Hs s\in[-r,0].
\ees 
The term $F(t,x_t,\dot{x}_t)$ represents a force depending on the current and past values of the position and velocity. The function $w\in L^1_{\mathrm{loc}}(\R_+)$ represents an external input.

Set $z_1(t)=x(t)$ and $z_2(t)=\dot{x}(t)$, and denote their corresponding history segments by $z_{1t}=x_t$ and $z_{2t}=\dot{x}_t$, respectively. Then \eqref{e:MSD} can be rewritten as
\bes
\left\{
\begin{aligned}
\dot{z}_1(t)&=z_2(t),\\
\dot{z}_2(t)&=-\frac{c(t)}{m}z_2(t)-\frac{k(t)}{m}z_1(t)-\frac{1}{m}F(t,z_{1t},z_{2t})+\frac{w(t)}{m}.
\end{aligned}
\right.
\ees
Let $Z(t)=(z_1(t),z_2(t))^T$ and $Z_t=(z_{1t},z_{2t})^T\in\cC^2:=C([-r,0];\R^2)$. We identify $F$ with the mapping $F:\R_+\times\mcC^2\ra\R$ defined by
\bes
F(t,\Phi):=F(t,\phi_1,\phi_2),\Hs \Phi=(\phi_1,\phi_2)^T\in\cC^2.
\ees
Then the above system takes the following abstract form:
\be\label{e:MSDr}
\dot{Z}(t)=-A(t)Z(t)+H(t,Z_t)+U(t),
\ee
where
\bes
A(t)=\begin{pmatrix}
0 & -1\\
{k(t)}/{m} & {c(t)}/{m}
\end{pmatrix},
\hs H(t,Z_t)=\begin{pmatrix}
0\\
-F(t,Z_t)/m
\end{pmatrix},
\hs
U(t)=
\begin{pmatrix}
0\\
w(t)/m
\end{pmatrix}.
\ees
We impose the following initial condition on system \eqref{e:MSDr}:
\be\label{e:MSDI}
Z(t)=\Phi(t)=(\phi_1(t),\phi_2(t))^T,\Hs t\in[-r,0],
\ee
{where $\phi_1\in C^1([-r,0];\R)$ and $\phi_2(t)=\dot{\phi}_1(t)$ for $t\in[-r,0]$.} 

Assume that $c, k\in C(\R_+)$ and $F$ is continuous. We further impose the following assumption on $F$:
\vs
\noindent{\bf (A0)} The function $F$ is locally Lipschitz continuous with respect to the history variable, uniformly on compact time intervals. 
More precisely, for any $R>0$ and any compact interval $J\subset \R_+$, there exists a constant $L>0$ such that
    \bes
    |F(t,\Phi)-F(t,\Psi)|\leq L\|\Phi-\Psi\|_{\mcC^2},\Hs \forall\, \Phi,\Psi\in\ol{B}_{\mcC^2}(R),\,\, t\in J.
    \ees
Here, $\ol{B}_{\mcC^2}(R)$ denotes the closed ball in $\mcC^2$ centered at the origin with radius $R$.
\vs
\noindent {\bf (A1)} There exists a function $b\in C_+(\R_+)$ such that
    \bes
    |F(t,\Phi)|\leq b(t)\|\Phi\|_{\mcC^2},\Hs \forall\,t\geq 0,\,\,\Phi\in\mcC^2.
    \ees
Under these assumptions, for any admissible initial function $\Phi\in\mcC^2$ ($\phi_2(t)=\dot{\phi}_1(t)$) and any $w\in L_{\mathrm{loc}}^1(\R_+)$, system \eqref{e:MSDr}-\eqref{e:MSDI} admits a unique global solution $Z(\cdot):=Z(\cdot;\Phi,U)$ on $[-r,+\8)$; see \cite{Jack,Kolmanovskii}.

Let $P:[0,+\8)\ra\R^{2\times 2}$ be a continuously differentiable, symmetric matrix-valued function that is positive definite for all $t\geq 0$. Assume that there exist constants $p_1\geq p_0>0$ such that
\be\label{e:p0p1}
p_0I_2\leq P(t)\leq p_1I_2,\Hs t\geq 0,
\ee
where $I_2$ denotes the $2\times 2$ identity matrix. Here and below, $A\leq B$ means that $B-A$ is positive semidefinite.
Suppose further that there exists a continuous function $p:[0,+\8)\ra\R$ satisfying
\be\label{e:Pt}
\dot{P}(t)-A(t)^TP(t)-P(t)A(t)\leq -p(t)P(t),\Hs t\geq 0.
\ee

\begin{remark}
We mention that condition \eqref{e:Pt} has been widely used in stability analysis. The interested reader is referred to \cite{Khalil,MMN,Rugh,ZBin} for the existence of continuously differentiable, symmetric positive definite matrix functions $P(t)$ satisfying this condition.
\end{remark}

We have the following stability result for system \eqref{e:MSDr}-\eqref{e:MSDI}.

\begin{theorem}\label{th:st}
Suppose that $p$ satisfies condition {\bf (H0)} and that
\bes
\kp:=\sqrt{\frac{p_1}{p_0}}\frac{1}{m}\sup_{t\geq 0}\int_{0}^{t} b(s)e^{-\frac{1}{2}\int_{s}^{t}p(\tau)\,d\tau}\,ds<1.
\ees
Then there exist positive constants $M_1,M_2,\lam$ such that for any $\theta\in[0,1]$, any admissible initial function $\Phi\in\mcC^2$, and any $w\in L^1_{\mathrm{loc}}(\R_+)$, the following estimate holds:
\bes
\|Z_t\|_{\cC^2}\leq M_1\(\|\Phi\|_{\mcC^2}+\sup_{\tau\in[0,\theta t]}\int_{\tau-1}^\tau |w(s)|\,ds\)e^{-\lam(1-\theta)t}\\
+M_2 \sup_{\tau\in[\theta t,t]}\int_{\tau-1}^{\tau}|w(s)|\,ds,\Hs t\geq 0.
\ees
\end{theorem}
\noindent{\bf Proof.}\,\,
We extend $P(t)$ to $[-r,+\infty)$ by setting $P(t)=P(0)$ for $t\in[-r,0)$ and use the same notation $P(t)$ for the extension. It follows from \eqref{e:p0p1} that
\be\label{e:p0p11}
p_0I_2\leq P(t)\leq p_1I_2,\Hs t\geq -r.
\ee
Define
\bes
V(t,Z):=Z^TP(t)Z,\Hs t\geq -r.
\ees
For any $t\geq 0$, using \eqref{e:Pt}, we obtain
\bes
\begin{aligned}
\dot V(t,Z(t))&=\dot{Z}(t)^TP(t)Z(t)+Z(t)^T\dot{P}(t)Z(t)+Z(t)^TP(t)\dot{Z}(t)\\
&=Z(t)^T(\dot{P}(t)-A(t)^TP(t)-P(t)A(t))Z(t)+2Z(t)^TP(t)H(t,Z_t)+2Z(t)^TP(t)U(t)\\
&\leq -p(t)Z(t)^TP(t)Z(t)+2Z(t)^TP(t)H(t,Z_t)+2Z(t)^TP(t)U(t)\\
&=-p(t)V(t,Z(t))+2Z(t)^TP(t)H(t,Z_t)+2Z(t)^TP(t)U(t).
\end{aligned}
\ees
Since $P(t)$ is symmetric and positive definite, there exists a unique symmetric positive definite matrix $P(t)^{{1}/{2}}$ such that \bes
P(t)=P(t)^{\frac{1}{2}}P(t)^{\frac{1}{2}}.\ees
Consequently,
\bes
V(t,Z(t))=Z(t)^TP(t)^{\frac{1}{2}}P(t)^{\frac{1}{2}}Z(t)=(P(t)^{\frac{1}{2}}Z(t))^T(P(t)^{\frac{1}{2}}Z(t)),
\ees
which implies that \bes \sqrt{V(t,Z(t))}=|P(t)^{1/2}Z(t)|.\ees Applying the Cauchy-Schwarz inequality yields
\be\label{e:xpb}
\begin{aligned}
|Z(t)^TP(t)H(t,Z_t)|&=|Z(t)^TP(t)^{1/2}P(t)^{1/2}H(t,Z_t)|\\
&\leq |P(t)^{1/2}Z(t)||P(t)^{1/2}H(t,Z_t)|\\
&\leq \sqrt{V(t,Z(t))}|P(t)^{1/2}||H(t,Z_t)|\\
&\leq \sqrt{V(t,Z(t))} \sqrt{p_1}\frac{b(t)}{m}\|Z_t\|_{\mcC^2}.
\end{aligned}
\ee
Here, $|P(t)^{1/2}|$ denotes the matrix norm induced by the Euclidean vector norm.
Similarly, it follows that
\be\label{e:xpu}
|Z(t)^TP(t)U(t)|\leq \sqrt{V(t,Z(t))}\sqrt{p_1}|U(t)|= \sqrt{V(t,Z(t))}\frac{\sqrt{p_1}}{m}|w(t)|.
\ee

For any $\ve>0$ and $t\geq -r$, let $y_{\ve}(t)=\sqrt{V(t,Z(t))+\ve}$. It follows from \eqref{e:xpb}-\eqref{e:xpu} that for $t\geq 0$,
\bes\label{e:ye}
\begin{aligned}
\dot{y}_{\ve}(t)=\frac{\dot{V}(t,Z(t))}{2\sqrt{V(t,Z(t))+\ve}}&\leq -\frac{p(t)V(t,Z(t))}{2\sqrt{V(t,Z(t))+\ve}}+\frac{Z(t)^TP(t)H(t,Z_t)}{\sqrt{V(t,Z(t))+\ve}}+\frac{Z(t)^TP(t)U(t)}{\sqrt{V(t,Z(t))+\ve}}\\
&\leq -\frac{p(t)V(t,Z(t))}{2\sqrt{V(t,Z(t))+\ve}}+\frac{|Z(t)^TP(t)H(t,Z_t)|}{\sqrt{V(t,Z(t))+\ve}}+\frac{|Z(t)^TP(t)U(t)|}{\sqrt{V(t,Z(t))+\ve}}\\
&\leq -\frac{p(t)}{2}y_{\ve}(t)+\frac{p(t)\ve}{2\sqrt{V(t,Z(t))+\ve}}+\sqrt{p_1}\frac{b(t)}{m}\|Z_t\|_{\mcC^2}+\frac{\sqrt{p_1}}{m}|w(t)|.\\
\end{aligned}
\ees
By \eqref{e:p0p11}, we have
\be\label{e:xv}
\sqrt{p_0}|Z(t)|\leq \sqrt{V(t,Z(t))}\leq y_{\ve}(t),\Hs \forall\, t\geq -r.
\ee
For $t\geq 0$, define the history segment $y_{\ve t}$ by
\bes
y_{\ve t}(s)=y_{\ve}(t+s),\Hs s\in[-r,0].
\ees
It then follows immediately that
\bes\label{e:z}
\|Z_t\|_{\mcC^2}=\sup_{s\in[t-r,t]}|Z(s)|\leq \frac{1}{\sqrt{p_0}}\sup_{s\in[t-r,t]} y_{\ve}(s)=\frac{1}{\sqrt{p_0}}\|y_{\ve t}\|_{\mcC}.
\ees
As a result, we can deduce the following inequality for $\dot {y}_{\ve}(t)$:
\be\label{e:yve}
\begin{aligned}
\dot{y}_{\ve}(t)&\leq -\frac{p(t)}{2}y_{\ve}(t)+\sqrt{\frac{p_1}{p_0}}\frac{b(t)}{m}\|y_{\ve t}\|_{\mcC}+\frac{\sqrt{p_1}}{m}|w(t)|+\frac{p(t)\ve}{2\sqrt{V(t,Z(t))+\ve}}\\
&\leq -\frac{p(t)}{2}y_{\ve}(t)+\sqrt{\frac{p_1}{p_0}}\frac{b(t)}{m}\|y_{\ve t}\|_{\mcC}+\frac{\sqrt{p_1}}{m}|w(t)|+\frac{\sqrt{\ve}}{2}|p(t)|,\Hs t\geq 0.
\end{aligned}
\ee
Moreover, by \eqref{e:p0p11} we have
\bes
y_{\ve}(t)=\sqrt{V(t,Z(t))+\ve}\leq \sqrt{p_1|Z(t)|^2+\ve}=\sqrt{p_1|\Phi(t)|^2+\ve},\Hs \forall\, t\in[-r,0].
\ees

Applying Theorem \ref{th:ii} to \eqref{e:yve}, we conclude that there exist positive constants $C_1,C_2,\lam$ such that for any $\theta\in[0,1]$ and $\Phi\in\mcC^2$,
\bes
\begin{aligned}
\|y_{\ve t}\|_{\mcC}&\leq C_1\(\sqrt{p_1\|\Phi\|_{\mcC^2}^2+\ve}+\frac{\sqrt{p_1}}{m}\sup_{\tau\in[0,\theta t]}\int_{\tau-1}^\tau |w(s)|\,ds+\frac{\sqrt{\ve}}{2}\sup_{\tau\in[0,\theta t]}\int_{\tau-1}^\tau |p(s)|\,ds\)e^{-\lam(1-\theta)t}\\
&\hs+C_2\(\frac{\sqrt{p_1}}{m}\sup_{\tau\in[\theta t,t]}\int_{\tau-1}^{\tau}|w(s)|\,ds+\frac{\sqrt{\ve}}{2}\sup_{\tau\in[\theta t,t]}\int_{\tau-1}^{\tau}|p(s)|\,ds\),\Hs \forall\, t\geq 0.
\end{aligned}
\ees
Fix $t\geq 0$. Then, letting $\ve\ra 0$, by \eqref{e:xv} we have
\bes
\begin{aligned}
\sup_{s\in[t-r,t]}\sqrt{V(s,Z(s))}&\leq C_1\(\sqrt{p_1}\|\Phi\|_{\mcC^2}+\frac{\sqrt{p_1}}{m}\sup_{\tau\in[0,\theta t]}\int_{\tau-1}^\tau |w(s)|\,ds\)e^{-\lam(1-\theta)t}\\
&\hs+C_2 \frac{\sqrt{p_1}}{m}\sup_{\tau\in[\theta t,t]}\int_{\tau-1}^{\tau}|w(s)|\,ds.
\end{aligned}
\ees
Moreover, we have for all $t\geq 0$,
\bes
\|Z_t\|_{\mcC^2}\leq C_1\(\sqrt{\frac{p_1}{p_0}}\|\Phi\|_{\mcC^2}+\sqrt{\frac{p_1}{p_0}}\frac{1}{m}\sup_{\tau\in[0,\theta t]}\int_{\tau-1}^\tau |w(s)|\,ds\)e^{-\lam(1-\theta)t}\\
+C_2 \sqrt{\frac{p_1}{p_0}}\frac{1}{m}\sup_{\tau\in[\theta t,t]}\int_{\tau-1}^{\tau}|w(s)|\,ds.
\ees
This completes the proof of Theorem \ref{th:st}.
 $\Box$

\begin{remark}
By constructing an appropriate Lyapunov function and applying the generalized Halanay inequality established in Theorem \ref{th:ii}, we obtain an ISS-type estimate for system \eqref{e:MSD}, valid for any external input $w\in L_{\mathrm{loc}}^1(\R_+)$. For any $\theta\in[0,1]$, the estimate in Theorem \ref{th:st} decomposes the effect of the input into an earlier contribution over $[0,\theta t]$, weighted by $e^{-\lam(1-\theta)t}$, and a recent contribution over $[\theta t,t]$, without this exponential factor. If $\sup_{\tau\in\R_+}\int_{\tau-1}^\tau |w(s)|\,ds<\infty$, the estimate implies that the state remains bounded. In particular, when $w\in L_{\mathrm{loc}}^{\infty}(\R_+)$ and $\theta=0$, it reduces to an exp-ISS estimate with a linear gain. Moreover, if $\lim_{t\ra+\infty}\int_{t-1}^t |w(s)|\,ds=0$, then $\|Z_t\|_{\mcC^2}\ra 0$ as $t\ra+\8$, indicating that the system exhibits the CICS property in a generalized sense.
\end{remark}

\section*{CRediT authorship contribution statement}

{\bf Mengran Li:} Writing-original draft, Writing-review \& editing. {\bf Desheng Li:} Writing-original draft, Writing-review \& editing.
\vs

\section*{Declaration of competing interest}

The authors declare that they have no known competing financial interests or personal relationships that could have appeared to influence the work reported in this paper.
\vs

\section*{Data availability}

No data was used for the research described in the article.
\vs

\section*{Acknowledgments}

This work was supported by the National Natural Science Foundation of China [No. 12271399].

\end{document}